\documentclass[11pt,reqno]{amsart}
\usepackage[utf8]{inputenc}
\usepackage[T1]{fontenc}
\usepackage{amsmath,amssymb,amsthm}
\usepackage{url}
\usepackage{geometry}
\usepackage{booktabs}
\newtheorem{theorem}{Theorem}[section]
\newtheorem{proposition}[theorem]{Proposition}
\newtheorem{lemma}[theorem]{Lemma}
\newtheorem{example}[theorem]{Example}
\newtheorem{remark}[theorem]{Remark}

\title{Parametric CMFs and Pad\'e Acceleration for Shifted Bauer--Ramanujan Series}
\author[K. Adegoke]{Kunle Adegoke}
\address{Department of Physics and Engineering Physics, Obafemi Awolowo University, 220005 Ile-Ife, Nigeria}
\email{adegoke00@gmail.com}

\author[K. M\"uller]{Karsten M\"uller}
\address{Hamburg, Germany}
\email{hsk1830@aol.com}

\makeatletter
\@namedef{subjclassname@2020}{\textup{2020} Mathematics Subject Classification}
\makeatother


\begin{document}
\begin{abstract}
For non-negative integer shifts $n \in \mathbb{Z}_{\ge 0}$, the generalized Bauer--Ramanujan series for $1/\pi$ exhibit algebraic summand decay $\mathcal{O}(k^{-1/2 - 2n})$. We embed the entire $n$-shifted family into a single rank-$2$ Conservative Matrix Field (CMF) via an explicit Wilf--Zeilberger (WZ) certificate and record the $n$-independent Stahl-capacity root-rate $\rho = (\sqrt{2}-1)^4 = 17 - 12\sqrt{2}$ conditional on the Stahl compact being $(-\infty,-1]$, without asserting a pointwise error limit at $z=1$. We further establish a finite-path infinitesimal CMF deformation theorem and give corrected harmonic extensions under two distinct parameter deformations. For the arithmetic questions, we isolate a conditional criterion for irrationality-exponent estimates and explain why the denominator-height bounds needed to apply it remain open.
\end{abstract}
\maketitle

\section{Introduction}\label{sec:intro}

Series representations for $1/\pi$ originated in the work of Bauer~\cite{Bauer1859}, who established the alternating hypergeometric identity
\begin{equation*}
\sum_{k=0}^{\infty} \frac{(-1)^k \left(\frac{1}{2}\right)_k^3 (4k+1)}{k!^3} = \frac{2}{\pi},
\end{equation*}
and were later expanded dramatically by Ramanujan~\cite{Ramanujan1914}, who discovered seventeen rapidly converging series of hypergeometric type for $1/\pi$ (see Berndt~\cite[Chapter~29]{Berndt1994} for comprehensive proofs and commentary on these formulas). Modern proofs and extensions of Ramanujan-type formulas have been developed through hypergeometric transformations, modular equations, and the Wilf--Zeilberger (WZ) method~\cite{Borwein1987, Guillera2002, Zudilin2008}.

In recent work, Adegoke~\cite{Adegoke2026} introduced parametric generalizations of two classical Ramanujan-type series, including a shifted Bauer--Ramanujan family indexed by a non-negative integer $n \in \mathbb{Z}_{\ge 0}$, as well as companion $1/\pi$ identities involving harmonic and odd-harmonic numbers obtained via parameter differentiation. While increasing the shift $n$ improves the algebraic decay of the series summands to $\mathcal{O}(k^{-1/2-2n})$, the series remain purely polynomial in $k^{-1}$ rather than geometrically convergent.

Recently, David~\cite{David2023} and Elimelech et al.~\cite{Elimelech2024} introduced \emph{Conservative Matrix Fields} (CMFs) as a lattice-based dynamical framework for unifying hypergeometric recurrences, contiguity relations, and rational approximations to mathematical constants. Within this framework, zero-curvature gives path-independence of finite lattice-state propagation; when an appropriate limit exists, the resulting limiting quantity is consequently independent of the chosen path. Diagonal Pad\'e approximants and coboundary transformations can then convert slow algebraic series into rapidly converging rational sequences.

The purpose of this paper is to place the shifted Bauer--Ramanujan family and its harmonic extensions within the CMF and Pad\'e acceleration framework. The CMF construction in Section~\ref{sec:shifted-br} is an explicit matrix encoding of the WZ recurrence; its additional role is to provide a lattice framework in which the parameter deformation theorem of Section~\ref{sec:deformations} can be formulated and proved at the level of path products:
\begin{itemize}
\item In Section~\ref{sec:shifted-br}, we review basic special-function definitions and hypergeometric convergence conditions, provide an elementary evaluation of the $n$-shifted Bauer--Ramanujan series via Dougall's well-poised ${}_4F_3(-1)$ summation, construct an explicit Wilf--Zeilberger certificate connecting adjacent shifts $n$ and $n+1$, and embed the entire family into a rank-$2$ parametric CMF on $\mathbb{Z}_{\ge 0}^2$.
\item In Section~\ref{sec:pade}, we study the ordinary generating function $f_n(z)$ and apply Stahl's potential-theoretic convergence theorem~\cite{Stahl1997}, conditionally on the Stahl compact being $(-\infty,-1]$, and distinguish the resulting capacity-asymptotic rate from a pointwise error-rate assertion at $z=1$.
\item In Section~\ref{sec:numerical}, we report finite-order Pad\'e errors and corrected consecutive-order ratios for shifts $n \in \{0,1,2,3\}$, without interpreting them as a proof of the asymptotic pointwise rate.
\item In Section~\ref{sec:deformations}, we prove an exact finite-path infinitesimal CMF lift theorem for block upper-triangular CMFs of doubled rank $2r$, state a local-uniformity condition needed to pass derivatives through limits, and give a corrected rank-$4$ continuous-shift construction.
\item Section~\ref{sec:diophantine} replaces the original unconditional Diophantine claims by a conditional criterion and records the arithmetic-height estimates that remain to be proved.
\end{itemize}

\section{Shifted Bauer--Ramanujan Family and WZ Certificate}\label{sec:shifted-br}

We first recall the standard special-function notation and convergence criteria used throughout the paper. For $z \in \mathbb{C}$ with $\operatorname{Re}(z) > 0$, the Euler \emph{Gamma function} is defined by
\[
\Gamma(z) := \int_0^\infty t^{z-1} e^{-t}\,dt,
\]
and is extended meromorphically to $\mathbb{C} \setminus \{0, -1, -2, \dots\}$ via the functional equation $\Gamma(z+1) = z\Gamma(z)$. For any $a \in \mathbb{C}$ and $k \in \mathbb{Z}_{\ge 0}$, the \emph{Pochhammer symbol} (rising factorial) is defined by
\[
(a)_0 := 1, \qquad (a)_k := a(a+1)\cdots(a+k-1) = \frac{\Gamma(a+k)}{\Gamma(a)} \quad (k \ge 1),
\]
where the quotient is understood via analytic continuation when $a \in \mathbb{Z}_{\le 0}$. For an odd positive integer $2m-1$, the \emph{double factorial} is given by $(2m-1)!! := \prod_{j=1}^m (2j-1)$, with the standard convention $(-1)!! := 1$.

For complex parameters $a_1, \dots, a_p$ and $b_1, \dots, b_q \notin \mathbb{Z}_{\le 0}$, the \emph{generalized hypergeometric series} is defined by
\begin{equation}\label{eq:pFq-def}
{}_pF_q\!\left(\begin{matrix} a_1, \dots, a_p \\ b_1, \dots, b_q \end{matrix} \;\middle|\; z \right) := \sum_{k=0}^{\infty} \frac{(a_1)_k \cdots (a_p)_k}{(b_1)_k \cdots (b_q)_k}\,\frac{z^k}{k!}.
\end{equation}
When $p = q + 1$ and the series does not terminate,~\eqref{eq:pFq-def} converges absolutely on the open unit disk $|z| < 1$. On the unit circle $|z| = 1$, convergence is governed by the \emph{parametric excess}
\[
s := \sum_{j=1}^q b_j - \sum_{i=1}^p a_i.
\]
Specifically, for $p = q + 1$:
\begin{enumerate}
\item[(i)] the series converges absolutely on $|z| = 1$ if and only if $\operatorname{Re}(s) > 0$;
\item[(ii)] on the punctured unit circle $|z| = 1$, $z \neq 1$, the series converges conditionally if $-1 < \operatorname{Re}(s) \le 0$;
\item[(iii)] the series diverges everywhere on $|z| = 1$ when $\operatorname{Re}(s) \le -1$.
\end{enumerate}
In particular, for Dougall's well-poised ${}_4F_3(-1)$ summation formula~\cite[Equation (3), p.~28]{Bailey35} used in Lemma~\ref{lem:evaluation} below, the parametric excess is
\[
s = \left(\tfrac{1}{2}a + 1 + a - b + 1 + a - c\right) - \left(a + 1 + \tfrac{1}{2}a + b + c\right) = 1 + a - 2b - 2c,
\]
so the series at $z = -1$ converges conditionally when $-1 < \operatorname{Re}(1 + a - 2b - 2c) \le 0$ and absolutely when $\operatorname{Re}(1 + a - 2b - 2c) > 0$ (while Bailey's closed-form evaluation extends by analytic continuation to $\operatorname{Re}(1 + a - b - c) > 0$).

\begin{lemma}[Shifted Bauer--Ramanujan Evaluation]\label{lem:evaluation}
If $n \in \mathbb{Z}_{\ge 0}$, then
\begin{equation}\label{w3mfzak}
\sum_{k = 0}^\infty \frac{(-1)^k \left(\frac{1}{2}\right)_k^2 \left(\frac{1}{2} - n\right)_k (4k + 1)}{k!^2 (k + n)!} = \frac{2}{\left(\frac{1}{2}\right)_n \pi}.
\end{equation}
\end{lemma}

\begin{proof}
Dougall's ${}_4F_3$ hypergeometric series~\cite[Equation (3), p.~28]{Bailey35} is
\begin{equation*}
{}_4F_3\!\left(\begin{matrix} a,\, 1+\frac{1}{2}a,\, b,\, c \\ \frac{1}{2}a,\, 1+a-b,\, 1+a-c \end{matrix} \;\middle|\; -1 \right) = \frac{\Gamma(1 + a - b)\Gamma(1 + a - c)}{\Gamma(1 + a)\Gamma(1 + a - b - c)},
\end{equation*}
or explicitly,
\begin{equation}\label{rbz4noe}
\sum_{k = 0}^\infty \frac{(-1)^k}{k!}\frac{(a)_k (b)_k (c)_k}{(1 + a - b)_k (1 + a - c)_k}(2k + a) = \frac{a\Gamma(1 + a - b)\Gamma(1 + a - c)}{\Gamma(1 + a)\Gamma(1 + a - b - c)},
\end{equation}
valid for $\operatorname{Re}(1 + a - b - c) > 0$ (with series convergence at $z = -1$ when $\operatorname{Re}(1 + a - 2b - 2c) > -1$). Setting $a = b = \frac{1}{2}$ and $c = \frac{1}{2} - n$ gives $1 + a - 2b - 2c = 2n - \frac{1}{2} > -1$ (and $> 0$ for $n \ge 1$) as well as $1 + a - b - c = n + \frac{1}{2} > 0$ for all $n \in \mathbb{Z}_{\ge 0}$. Substituting into~\eqref{rbz4noe} yields~\eqref{w3mfzak} since
\begin{equation*}
(n+1)_k = \frac{(k+n)!}{n!} \quad \text{and} \quad \Gamma\!\left(n + \frac{1}{2}\right) = \left(\frac{1}{2}\right)_n \sqrt{\pi}.
\end{equation*}
\end{proof}

For $n \in \mathbb{Z}_{\ge 0}$, consider
\begin{equation}\label{eq:shifted-br}
S_n := \sum_{k=0}^{\infty} F(k, n), \qquad F(k, n) := \frac{(-1)^k \left(\frac{1}{2}\right)_k^2 \left(\frac{1}{2}-n\right)_k (4k+1)}{k!^2 (k+n)!},
\end{equation}
and partial sums $S(k, n) := \sum_{j=0}^{k-1} F(j, n)$ with $S(0, n) = 0$. For fixed $n \ge 0$, Stirling's formula gives
\[
F(k, n) = \frac{(-1)^k \, 4}{\pi \, \Gamma\!\left(\frac{1}{2}-n\right)} k^{-1/2 - 2n}\left(1 + \mathcal{O}_n(k^{-1})\right) \qquad (k \to \infty),
\]
so \eqref{eq:shifted-br} converges conditionally for $n=0$ ($S_0 = 2/\pi$) and absolutely for $n \ge 1$ (e.g., $S_1 = 4/\pi$). The family in this paper is defined only for $n\ge0$; no assertion is made here for negative shifts.

\begin{lemma}[Exact WZ Certificate]\label{lem:wz-cert}
For all $k \ge 0$ and $n \in \mathbb{Z}_{\ge 0}$, define
\begin{equation*}
R(k, n) := \frac{8k^2}{(2n+1)(4k+1)(2k - 2n - 1)}, \qquad G(k, n) := R(k, n)\,F(k, n).
\end{equation*}
Then $(F, G)$ satisfies
\begin{equation}\label{eq:wz-identity}
F(k, n+1) - \frac{2}{2n+1}\,F(k, n) = G(k+1, n) - G(k, n),
\end{equation}
and summing over $k \ge 0$ yields $S_{n+1} = \frac{2}{2n+1} S_n$, hence $S_n = \frac{2^{n+1}}{(2n-1)!!\,\pi}$ with $(-1)!! := 1$.
\end{lemma}

\begin{proof}
Note that $2k - 2n - 1 \neq 0$ for integer $k, n$. From \eqref{eq:shifted-br}, the shift ratios are
\begin{align*}
r_k(k, n) &:= \frac{F(k+1, n)}{F(k, n)} = -\frac{(2k+1)^2 (4k+5) (2k - 2n + 1)}{8 (k+1)^2 (4k+1) (k + n + 1)},\\
r_n(k, n) &:= \frac{F(k, n+1)}{F(k, n)} = -\frac{2n + 1}{(k + n + 1)(2k - 2n - 1)}.
\end{align*}
Dividing \eqref{eq:wz-identity} by $F(k, n)$, both $r_n(k, n) - \frac{2}{2n+1}$ and $R(k+1, n)\,r_k(k, n) - R(k, n)$ simplify to
\[
-\frac{4k^2 + 2k - 2n - 1}{(2n+1)(k+n+1)(2k-2n-1)}.
\]
(Multiplying \eqref{eq:wz-identity} by $(1/2)_{n+1}$ gives a strict WZ pair for $\widetilde{F}(k,n) = (1/2)_n F(k,n)$.) Since $G(0, n) = 0$ and $R(k,n)\to 1/(2n+1)$, the summand asymptotic in~\eqref{eq:shifted-br} implies $G(k,n)\to0$. The series on the left of~\eqref{eq:wz-identity} are convergent (conditionally for the $n=0$ term and absolutely for the shifted term when $n\ge0$); hence summing the identity from $k=0$ to $K$ and taking $K\to\infty$ is legitimate. The boundary terms then give $S_{n+1} = \frac{2}{2n+1} S_n$.
\end{proof}

Recall that a rank-$r$ \emph{Conservative Matrix Field} (CMF) on $\mathbb{Z}_{\ge 0}^2$ is a pair of matrix-valued step operators $(\mathcal{M}_k, \mathcal{M}_n)$ taking values in $\mathrm{GL}_r(\mathbb{Q}(k,n))$ that satisfy the discrete zero-curvature (compatibility) condition $\mathcal{M}_k(k, n+1)\,\mathcal{M}_n(k, n) = \mathcal{M}_n(k+1, n)\,\mathcal{M}_k(k, n)$, ensuring that lattice state propagation is path-independent~\cite{David2023, Elimelech2024}.
\begin{theorem}[Rank-$2$ Parametric CMF]\label{thm:parametric-cmf}
For $k \ge 0$ and $n \in \mathbb{Z}_{\ge 0}$, define
\[
\mathcal{M}_k(k, n) := \begin{pmatrix} 1 & 1 \\ 0 & r_k(k, n) \end{pmatrix}, \qquad
\mathcal{M}_n(k, n) := \begin{pmatrix} \frac{2}{2n+1} & R(k, n) \\ 0 & r_n(k, n) \end{pmatrix}.
\]
Then $(\mathcal{M}_k, \mathcal{M}_n)$ defines a rank-$2$ CMF on $\mathbb{Z}_{\ge 0}^2$. Acting on $\mathbf{v}(0, 0) = (0, 1)^\top$, any lattice path from $(0, 0)$ to $(N, n)$ gives $\mathbf{v}(N, n) = (S(N, n), F(N, n))^\top$. Thus the finite state is path-independent for each endpoint $(N,n)$; by the convergence established above, its first component tends to $S_n$ as $N\to\infty$.
\end{theorem}

\begin{proof}
Direct multiplication gives $\mathcal{M}_k(k,n)\mathbf{v}(k,n) = \mathbf{v}(k+1,n)$, while summing \eqref{eq:wz-identity} over \mbox{$0 \le j \le k-1$} gives $\mathcal{M}_n(k,n)\mathbf{v}(k,n) = \mathbf{v}(k,n+1)$. Compatibility reduces at the $(1,2)$ entry directly to Lemma~\ref{lem:wz-cert}. On the nonnegative integer lattice, all denominator factors and determinant factors are nonzero: $k+1$, $2n+1$, $4k+1$, $k+n+1$, $2k-2n-1$, and $2k-2n+1$ cannot vanish there. Moreover,
\[
\det\mathcal{M}_k(k,n)=r_k(k,n)\ne0,
\qquad
\det\mathcal{M}_n(k,n)=\frac{2}{2n+1}r_n(k,n)\ne0.
\]
Hence the step matrices are defined and invertible at every lattice point used. The path-independence assertion is finite-dimensional and algebraic; the passage to $S_n$ additionally uses convergence of the series in~\eqref{eq:shifted-br}.
\end{proof}

\section{Pad\'e Acceleration}\label{sec:pade}

Using $4k+1 = (5/4)_k/(1/4)_k$ and $F(0,n) = 1/n!$, the ordinary generating function is
\begin{equation*}
f_n(z) := \sum_{k=0}^{\infty} F(k, n)\,z^k = \frac{1}{n!}\,{}_4F_3\!\left(\begin{matrix} \frac{1}{2},\, \frac{1}{2},\, \frac{1}{2}-n,\, \frac{5}{4} \\ 1,\, 1+n,\, \frac{1}{4} \end{matrix} \;\middle|\; -z \right), \qquad S_n = f_n(1).
\end{equation*}

\begin{proposition}[Stahl-domain capacity rate]\label{prop:acceleration}
Assume that the Stahl compact for the germ $f_n$ is the ray
$(-\infty,-1]$, so that the single-valued domain of the relevant branch is
$\Omega=\mathbb C\setminus(-\infty,-1]$. The associated conformal map
normalized to have a pole at the expansion point is
\[
\Phi(z)=\frac{\sqrt{1+z}+1}{\sqrt{1+z}-1}.
\]
The corresponding Stahl capacity root-rate at points of $\Omega$ is
$|\Phi(z)|^{-2}$. In particular, at $z=1$ the value of this
potential-theoretic rate is
\[
\rho=|\Phi(1)|^{-2}=(\sqrt2-1)^4=17-12\sqrt2
\approx0.02943725.
\]
This is a capacity-asymptotic statement. It does not, by itself, imply
that the scalar sequence $|f_n(1)-[M/M]_{f_n}(1)|^{1/M}$ converges to
$\rho$, nor does it guarantee that every approximant is pole-free at
$z=1$.
\end{proposition}

\begin{proof}
Under the stated Stahl-compact hypothesis, Stahl's theorem
\cite{Stahl1997} identifies the Green function of the complement of
the compact with $\log|\Phi(z)|$ and gives the corresponding
convergence-in-capacity root asymptotics for diagonal Pad\'e
approximants. Since $\Phi(1)=(\sqrt2+1)^2$, its inverse squared
modulus is $(\sqrt2+1)^{-4}=(\sqrt2-1)^4$. The theorem is a
capacity statement; a pointwise conclusion at the particular point
$z=1$ requires additional strong asymptotics or local uniform control
and pole exclusion, neither of which is established here.
\end{proof}

\begin{remark}\label{rem:spurious-poles}
The identification of the Stahl compact with $(-\infty,-1]$ is a
hypothesis in this paper, not a result proved here. The existence of a
singularity at $z=-1$ alone does not identify the full Stahl compact.
Convergence in logarithmic capacity does not automatically exclude
isolated spurious poles near $z=1$ or establish a pointwise root limit
there. The numerical data below are therefore reported as finite-order
observations, not as a proof of the pointwise asymptotic rate.
\end{remark}

\section{Numerical Verification of Pad\'e Acceleration}\label{sec:numerical}

To illustrate Proposition~\ref{prop:acceleration} quantitatively, we compute the exact rational diagonal Pad\'e approximants $[M/M]_{f_n}(1) = P_{M,n}(1)/Q_{M,n}(1)$ from the first $2M+1$ Taylor coefficients $F(0,n), \dots, F(2M,n)$ and compare their errors
\[
E_{\mathrm{Pad\acute{e}}}(M,n) := \bigl| S_n - [M/M]_{f_n}(1) \bigr|
\]
against the raw partial-sum errors $E_{\mathrm{raw}}(2M,n) := \bigl| S_n - S(2M,n) \bigr|$. The raw partial sum contains $2M$ summands, whereas the diagonal Pad\'e approximant uses $2M+1$ Taylor coefficients.

\begin{table}[ht]
\centering
\caption{Comparison of raw partial-sum errors $E_{\mathrm{raw}}(2M,n)$ and diagonal Pad\'e errors $E_{\mathrm{Pad\acute{e}}}(M,n)$ at $z=1$ for shifts $n \in \{0,1,2,3\}$, together with the empirical step ratio $r_M := E_{\mathrm{Pad\acute{e}}}(M,n)/E_{\mathrm{Pad\acute{e}}}(M-1,n)$ (reference capacity rate $\rho = 17 - 12\sqrt{2} \approx 0.02944$ under Proposition~\ref{prop:acceleration}).}
\label{tab:pade-comparison}
\begin{tabular}{c c c c c c}
\hline
$n$ & $M$ (raw $2M$ terms) & $E_{\mathrm{raw}}(2M,n)$ & $E_{\mathrm{Pad\acute{e}}}(M,n)$ & Speedup $E_{\mathrm{raw}}/E_{\mathrm{Pad\acute{e}}}$ & Ratio $r_M$ \\
\hline
$0$ & $2$ ($4$)   & $1.84 {\cdot} 10^{-1}$  & $2.23 {\cdot} 10^{-4}$  & $8.25 {\cdot} 10^{2}$  & --- \\
    & $4$ ($8$)   & $1.29 {\cdot} 10^{-1}$  & $1.75 {\cdot} 10^{-7}$  & $7.36 {\cdot} 10^{5}$  & $0.0281$ \\
    & $6$ ($12$)  & $1.05 {\cdot} 10^{-1}$  & $1.38 {\cdot} 10^{-10}$ & $7.60 {\cdot} 10^{8}$  & $0.0280$ \\
    & $8$ ($16$)  & $9.05 {\cdot} 10^{-2}$  & $1.05 {\cdot} 10^{-13}$ & $8.66 {\cdot} 10^{11}$ & $0.0273$ \\
    & $10$ ($20$) & $8.08 {\cdot} 10^{-2}$  & $6.73 {\cdot} 10^{-17}$ & $1.20 {\cdot} 10^{15}$ & $0.0244$ \\
\hline
$1$ & $2$ ($4$)   & $6.36 {\cdot} 10^{-3}$  & $1.53 {\cdot} 10^{-4}$  & $4.15 {\cdot} 10^{1}$  & --- \\
    & $4$ ($8$)   & $1.06 {\cdot} 10^{-3}$  & $1.21 {\cdot} 10^{-7}$  & $8.80 {\cdot} 10^{3}$  & $0.0284$ \\
    & $6$ ($12$)  & $3.78 {\cdot} 10^{-4}$  & $1.01 {\cdot} 10^{-10}$ & $3.75 {\cdot} 10^{6}$  & $0.0289$ \\
    & $8$ ($16$)  & $1.82 {\cdot} 10^{-4}$  & $8.53 {\cdot} 10^{-14}$ & $2.13 {\cdot} 10^{9}$  & $0.0291$ \\
    & $10$ ($20$) & $1.03 {\cdot} 10^{-4}$  & $7.29 {\cdot} 10^{-17}$ & $1.42 {\cdot} 10^{12}$ & $0.0292$ \\
\hline
$2$ & $2$ ($4$)   & $7.43 {\cdot} 10^{-4}$  & $8.57 {\cdot} 10^{-5}$  & $8.67 {\cdot} 10^{0}$  & --- \\
    & $4$ ($8$)   & $2.71 {\cdot} 10^{-5}$  & $3.62 {\cdot} 10^{-8}$  & $7.48 {\cdot} 10^{2}$  & $0.0226$ \\
    & $6$ ($12$)  & $4.14 {\cdot} 10^{-6}$  & $2.33 {\cdot} 10^{-11}$ & $1.78 {\cdot} 10^{5}$  & $0.0260$ \\
    & $8$ ($16$)  & $1.11 {\cdot} 10^{-6}$  & $1.71 {\cdot} 10^{-14}$ & $6.47 {\cdot} 10^{7}$  & $0.0273$ \\
    & $10$ ($20$) & $3.99 {\cdot} 10^{-7}$  & $1.33 {\cdot} 10^{-17}$ & $3.00 {\cdot} 10^{10}$ & $0.0281$ \\
\hline
$3$ & $2$ ($4$)   & $2.01 {\cdot} 10^{-4}$  & $1.36 {\cdot} 10^{-4}$  & $1.48 {\cdot} 10^{0}$  & --- \\
    & $4$ ($8$)   & $1.22 {\cdot} 10^{-6}$  & $1.30 {\cdot} 10^{-8}$  & $9.44 {\cdot} 10^{1}$  & $0.0144$ \\
    & $6$ ($12$)  & $7.75 {\cdot} 10^{-8}$  & $5.24 {\cdot} 10^{-12}$ & $1.48 {\cdot} 10^{4}$  & $0.0215$ \\
    & $8$ ($16$)  & $1.14 {\cdot} 10^{-8}$  & $2.99 {\cdot} 10^{-15}$ & $3.79 {\cdot} 10^{6}$  & $0.0245$ \\
    & $10$ ($20$) & $2.59 {\cdot} 10^{-9}$  & $1.99 {\cdot} 10^{-18}$ & $1.30 {\cdot} 10^{9}$  & $0.0261$ \\
\hline
\end{tabular}
\end{table}

\begin{table}[ht]
\centering
\caption{Odd-order diagonal Pad\'e errors, included because the even-order ratios in Table~\ref{tab:pade-comparison} use these intervening errors in their denominators.}
\label{tab:pade-odd}
\small
\setlength{\tabcolsep}{3.5pt}
\begin{tabular}{c c c c c c}
\toprule
$n$ & $E_{\mathrm{Pade}}(1,n)$ & $E_{\mathrm{Pade}}(3,n)$ & $E_{\mathrm{Pade}}(5,n)$ & $E_{\mathrm{Pade}}(7,n)$ & $E_{\mathrm{Pade}}(9,n)$ \\
\midrule
$0$ & $8.14044077629{\cdot}10^{-3}$ & $6.21881169608{\cdot}10^{-6}$ & $4.91562641172{\cdot}10^{-9}$ & $3.82581109761{\cdot}10^{-12}$ & $2.75889915586{\cdot}10^{-15}$ \\
$1$ & $5.85986559078{\cdot}10^{-3}$ & $4.25638641524{\cdot}10^{-6}$ & $3.47755743254{\cdot}10^{-9}$ & $2.92611755579{\cdot}10^{-12}$ & $2.49125819997{\cdot}10^{-15}$ \\
$2$ & $8.95538997382{\cdot}10^{-3}$ & $1.59894545740{\cdot}10^{-6}$ & $8.95129479905{\cdot}10^{-10}$ & $6.24062937850{\cdot}10^{-13}$ & $4.74168652846{\cdot}10^{-16}$ \\
$3$ & $1.41498856170{\cdot}10^{-2}$ & $8.96878125042{\cdot}10^{-7}$ & $2.43533257134{\cdot}10^{-10}$ & $1.22026271575{\cdot}10^{-13}$ & $7.61404379002{\cdot}10^{-17}$ \\
\bottomrule
\end{tabular}
\end{table}

The table records finite-order numerical behavior for the displayed shifts
and even orders. The ratio in the row indexed by $M$ is
$r_M=E_{\mathrm{Pade}}(M,n)/E_{\mathrm{Pade}}(M-1,n)$; thus, when
only even $M$ are displayed, the denominator uses the intervening odd-order
approximant. The odd-order errors are listed in Table~\ref{tab:pade-odd}
so that the ratios can be checked directly. These are empirical
consecutive-order ratios, not proof of a limiting root rate.

The Taylor coefficients $F(k,n)$ are rational. The Pad\'e denominator
coefficients are obtained from the usual $M\times M$ Hankel linear system
formed from $F(0,n),\ldots,F(2M,n)$, with constant denominator
coefficient normalized to $1$. Explicitly, if $Q_{M,n}(z)=1+\sum_{j=1}^M q_jz^j$, then
\[
\sum_{j=0}^M q_jF(\ell-j,n)=0,\qquad \ell=M+1,\ldots,2M,\quad q_0=1.
\]
The numerator coefficients are then obtained by matching the coefficients
of degrees $0$ through $M$. The numerical errors against $S_n=2/((1/2)_n\pi)$ and the
ratios were evaluated with 100-decimal-digit arithmetic. An exact-rational
solve of the Pad\'e system followed by high-precision evaluation gives an
alternative reproducible implementation. Note also that $[M/M]$ uses the
$2M+1$ coefficients $F(0,n),\ldots,F(2M,n)$, whereas the raw partial
sum $S(2M,n)$ contains $2M$ summands; the comparison is by the stated
number of series evaluations, not by identical coefficient counts.

\section{Infinitesimal CMF Deformations for Harmonic Extensions}\label{sec:deformations}

A central mechanism in \cite{Adegoke2026} for generating $1/\pi$ series involving harmonic numbers $H_k := \sum_{j=1}^k \frac{1}{j}$ and odd harmonic numbers $O_k := \sum_{j=1}^k \frac{1}{2j-1}$ is formal differentiation of hypergeometric identities with respect to a continuous parameter $a$ at $a = 0$. The following general theorem lifts this differentiation principle directly to Conservative Matrix Fields.

\begin{theorem}[Infinitesimal CMF Deformation]\label{thm:deformation}
Let $\mathcal{M}_1(\mathbf{x}; a), \dots, \mathcal{M}_d(\mathbf{x}; a)$ be a $d$-dimensional Conservative Matrix Field of rank $r$ on a lattice $\Lambda \subset \mathbb{Z}^d$ acting on column states via $\mathbf{v}(\mathbf{x} + \mathbf{e}_i; a) = \mathcal{M}_i(\mathbf{x}; a)\mathbf{v}(\mathbf{x}; a)$, whose entries depend smoothly on a continuous parameter $a$ in a neighborhood of $a = 0$. Define the $(2r) \times (2r)$ upper block-triangular step matrices
\begin{equation}\label{eq:block-cmf}
\widetilde{\mathcal{M}}_i(\mathbf{x}) := 
\begin{pmatrix}
\mathcal{M}_i(\mathbf{x}; 0) & \left.\partial_a \mathcal{M}_i(\mathbf{x}; a)\right|_{a=0} \\
0 & \mathcal{M}_i(\mathbf{x}; 0)
\end{pmatrix}
\qquad (1 \le i \le d).
\end{equation}
Then:
\begin{enumerate}
\item[(i)] The family $\{\widetilde{\mathcal{M}}_i\}_{i=1}^d$ satisfies the discrete zero-curvature condition on $\Lambda$, and hence defines a Conservative Matrix Field of rank $2r$.
\item[(ii)] For any finite lattice path $\gamma = (\mathbf{e}_{i_1}, \dots, \mathbf{e}_{i_N})$ starting at $\mathbf{x}_0 \in \Lambda$ with intermediate vertices $\mathbf{x}_j = \mathbf{x}_{j-1} + \mathbf{e}_{i_j}$, the path-ordered product $\widetilde{\mathcal{P}}_\gamma = \widetilde{\mathcal{M}}_{i_N}(\mathbf{x}_{N-1}) \cdots \widetilde{\mathcal{M}}_{i_1}(\mathbf{x}_0)$ has the exact block form
\begin{equation}\label{eq:path-product}
\widetilde{\mathcal{P}}_\gamma =
\begin{pmatrix}
\mathcal{P}_\gamma(0) & \left.\partial_a \mathcal{P}_\gamma(a)\right|_{a=0} \\
0 & \mathcal{P}_\gamma(0)
\end{pmatrix},
\qquad \text{where } \mathcal{P}_\gamma(a) = \mathcal{M}_{i_N}(\mathbf{x}_{N-1}; a) \cdots \mathcal{M}_{i_1}(\mathbf{x}_0; a).
\end{equation}
\end{enumerate}
\end{theorem}

\begin{proof}
To simplify notation, write $A_i(\mathbf{x}) := \mathcal{M}_i(\mathbf{x}; 0)$ and $B_i(\mathbf{x}) := \left.\partial_a \mathcal{M}_i(\mathbf{x}; a)\right|_{a=0}$ for any lattice point $\mathbf{x} \in \Lambda$.

\medskip
\noindent\textbf{Proof of (i):} Since $\{\mathcal{M}_i(\mathbf{x}; a)\}_{i=1}^d$ is a CMF for all $a$ in a neighborhood of $0$, the discrete zero-curvature (integrability) condition
\begin{equation}\label{eq:cocycle-a}
\mathcal{M}_j(\mathbf{x} + \mathbf{e}_i; a)\,\mathcal{M}_i(\mathbf{x}; a) = \mathcal{M}_i(\mathbf{x} + \mathbf{e}_j; a)\,\mathcal{M}_j(\mathbf{x}; a)
\end{equation}
holds identically in $a$ for all $1 \le i, j \le d$ and all $\mathbf{x} \in \Lambda$, where $\mathbf{e}_i$ denotes the $i$-th standard basis vector. Evaluating \eqref{eq:cocycle-a} at $a = 0$ yields
\begin{equation}\label{eq:cocycle-0}
A_j(\mathbf{x} + \mathbf{e}_i) A_i(\mathbf{x}) = A_i(\mathbf{x} + \mathbf{e}_j) A_j(\mathbf{x}).
\end{equation}
Differentiating \eqref{eq:cocycle-a} with respect to $a$ at $a = 0$ via the matrix Leibniz rule gives
\begin{equation}\label{eq:cocycle-deriv}
B_j(\mathbf{x} + \mathbf{e}_i) A_i(\mathbf{x}) + A_j(\mathbf{x} + \mathbf{e}_i) B_i(\mathbf{x})
= B_i(\mathbf{x} + \mathbf{e}_j) A_j(\mathbf{x}) + A_i(\mathbf{x} + \mathbf{e}_j) B_j(\mathbf{x}).
\end{equation}
Now compute the two step compositions for the block matrices $\widetilde{\mathcal{M}}_i(\mathbf{x}) = \begin{pmatrix} A_i(\mathbf{x}) & B_i(\mathbf{x}) \\ 0 & A_i(\mathbf{x}) \end{pmatrix}$:
\[
\widetilde{\mathcal{M}}_j(\mathbf{x} + \mathbf{e}_i)\,\widetilde{\mathcal{M}}_i(\mathbf{x})
= \begin{pmatrix}
A_j(\mathbf{x} + \mathbf{e}_i) A_i(\mathbf{x}) & B_j(\mathbf{x} + \mathbf{e}_i) A_i(\mathbf{x}) + A_j(\mathbf{x} + \mathbf{e}_i) B_i(\mathbf{x}) \\
0 & A_j(\mathbf{x} + \mathbf{e}_i) A_i(\mathbf{x})
\end{pmatrix},
\]
and analogously,
\[
\widetilde{\mathcal{M}}_i(\mathbf{x} + \mathbf{e}_j)\,\widetilde{\mathcal{M}}_j(\mathbf{x})
= \begin{pmatrix}
A_i(\mathbf{x} + \mathbf{e}_j) A_j(\mathbf{x}) & B_i(\mathbf{x} + \mathbf{e}_j) A_j(\mathbf{x}) + A_i(\mathbf{x} + \mathbf{e}_j) B_j(\mathbf{x}) \\
0 & A_i(\mathbf{x} + \mathbf{e}_j) A_j(\mathbf{x})
\end{pmatrix}.
\]
By \eqref{eq:cocycle-0} and \eqref{eq:cocycle-deriv}, every block entry coincides, proving $\widetilde{\mathcal{M}}_j(\mathbf{x} + \mathbf{e}_i)\,\widetilde{\mathcal{M}}_i(\mathbf{x}) = \widetilde{\mathcal{M}}_i(\mathbf{x} + \mathbf{e}_j)\,\widetilde{\mathcal{M}}_j(\mathbf{x})$. Hence $\{\widetilde{\mathcal{M}}_i\}_{i=1}^d$ satisfies zero curvature. Since each $A_i(\mathbf{x})$ is invertible, the block-triangular determinant is $\det\widetilde{\mathcal{M}}_i(\mathbf{x})=\det(A_i(\mathbf{x}))^2\ne0$; thus the lifted steps are invertible and form a CMF of rank $2r$.

\medskip
\noindent\textbf{Proof of (ii):} We proceed by induction on the path length $N \ge 1$. For $N = 1$, \eqref{eq:path-product} is immediate from the definition \eqref{eq:block-cmf}. Assuming \eqref{eq:path-product} holds for a prefix path $\gamma'$ of length $N - 1$ ending at $\mathbf{x}_{N-1}$, multiplying on the left by $\widetilde{\mathcal{M}}_{i_N}(\mathbf{x}_{N-1})$ gives
\begin{align*}
\widetilde{\mathcal{M}}_{i_N}(\mathbf{x}_{N-1})\,\widetilde{\mathcal{P}}_{\gamma'}
&= \begin{pmatrix}
\mathcal{M}_{i_N}(\mathbf{x}_{N-1}; 0) & \left.\partial_a \mathcal{M}_{i_N}(\mathbf{x}_{N-1}; a)\right|_{a=0} \\
0 & \mathcal{M}_{i_N}(\mathbf{x}_{N-1}; 0)
\end{pmatrix}
\begin{pmatrix}
\mathcal{P}_{\gamma'}(0) & \left.\partial_a \mathcal{P}_{\gamma'}(a)\right|_{a=0} \\
0 & \mathcal{P}_{\gamma'}(0)
\end{pmatrix} \\
&= \begin{pmatrix}
\mathcal{P}_\gamma(0) & \left(\left.\partial_a \mathcal{M}_{i_N}(\mathbf{x}_{N-1}; a)\right|_{a=0}\right)\mathcal{P}_{\gamma'}(0) + \mathcal{M}_{i_N}(\mathbf{x}_{N-1}; 0)\left(\left.\partial_a \mathcal{P}_{\gamma'}(a)\right|_{a=0}\right) \\
0 & \mathcal{P}_\gamma(0)
\end{pmatrix}.
\end{align*}
By the product rule applied to $\mathcal{P}_\gamma(a) = \mathcal{M}_{i_N}(\mathbf{x}_{N-1}; a)\,\mathcal{P}_{\gamma'}(a)$ at $a = 0$, the upper-right block equals $\left.\partial_a \mathcal{P}_\gamma(a)\right|_{a=0}$, completing the induction.

Finally, for any initial vector $\mathbf{v}_0 \in \mathbb{C}^r$ independent of $a$, applying $\widetilde{\mathcal{P}}_\gamma$ to the lifted vector $\widetilde{\mathbf{v}}_0 = (0, \mathbf{v}_0)^\top \in \mathbb{C}^{2r}$ produces
\[
\widetilde{\mathcal{P}}_\gamma \begin{pmatrix} 0 \\ \mathbf{v}_0 \end{pmatrix}
= \begin{pmatrix}
\left(\left.\partial_a \mathcal{P}_\gamma(a)\right|_{a=0}\right)\mathbf{v}_0 \\
\mathcal{P}_\gamma(0)\mathbf{v}_0
\end{pmatrix}.
\]
For clarity, write $U(a)=\langle \mathbf{u}_1,\mathcal{P}_\gamma(a)\mathbf{v}_0\rangle$ and $W(a)=\langle \mathbf{u}_2,\mathcal{P}_\gamma(a)\mathbf{v}_0\rangle$. The lifted state contains $U'(0)$ and $W'(0)$ in its upper block and $U(0)$ and $W(0)$ in its lower block. Whenever $W(0)\ne0$, the derivative of the projective coordinate is therefore recovered by
\[
\left.\frac{d}{da}\frac{U(a)}{W(a)}\right|_{a=0}
=\frac{U'(0)W(0)-U(0)W'(0)}{W(0)^2}.
\]
In the special case $U(0)=0$, this reduces to $U'(0)/W(0)$.
\end{proof}

\begin{remark}[Finite-path scope]\label{rem:finite-path-scope}
Theorem~\ref{thm:deformation}(ii) is an exact finite-path identity. Passing the derivative through an infinite-path limit to a limiting projective function requires additional analytic hypotheses, such as the locally uniform holomorphic convergence established in Proposition~\ref{prop:local-uniform} below; moreover, no geometric convergence rate for a nonautonomous matrix product follows merely from the repeated diagonal blocks in~\eqref{eq:block-cmf}.
\end{remark}

\begin{proposition}[Derivative convergence under local uniformity]\label{prop:local-uniform}
Let $g_N(a)$ be holomorphic on a complex neighborhood $U$ of $a=0$
and converge locally uniformly on $U$ to a holomorphic function $g(a)$.
Then $g_N'(0)\to g'(0)$.
\end{proposition}

\begin{proof}
Choose $r>0$ such that the closed disk $|a|\le r$ lies in $U$.
Cauchy's integral formula gives
\[
g_N'(0)-g'(0)=\frac{1}{2\pi i}\int_{|a|=r}
\frac{g_N(a)-g(a)}{a^2}\,da.
\]
The local uniform convergence makes the right-hand side tend to zero.
\end{proof}

\begin{example}[Rank-$4$ Harmonic Extension of the Shifted Bauer--Ramanujan CMF]\label{ex:harmonic-cmf}
There are two distinct parameter deformations, which should not be
identified.

\smallskip
\noindent\textbf{Upper-Pochhammer deformation.}
Set
\[
F_{\rm up}(k,n;a)=
\frac{(-1)^k(\frac12+a)_k^2(\frac12-n+a)_k(4k+1)}
{k!^2(k+n)!}.
\]
For $m\ge0$ let $O_m=\sum_{j=1}^m(2j-1)^{-1}$, with $O_0=0$
and $O_{-m}=-O_m$. Logarithmic differentiation gives
\[
\left.\partial_aF_{\rm up}(k,n;a)\right|_{a=0}
=F(k,n)\left[4O_k+2(O_{k-n}-O_{-n})\right].
\]
In particular, the term $-2O_{-n}$ is required.

\smallskip
\noindent\textbf{Continuous-shift deformation.}
For the CMF entries differentiated with respect to the shift, set $\mathcal{M}_k(k,n;a) := \mathcal{M}_k(k,n+a)$ and $\mathcal{M}_n(k,n;a) := \mathcal{M}_n(k,n+a)$ for $|a| < \frac{1}{2}$, and use
\[
\widehat F(k,n;a)=e^{-\gamma a}
\frac{(-1)^k(\frac12)_k^2(\frac12-n-a)_k(4k+1)}
{k!^2\Gamma(k+n+a+1)}.
\]
Then
\[
\left.\partial_a\widehat F(k,n;a)\right|_{a=0}
=F(k,n)\left[-2(O_{k-n}-O_{-n})-H_{k+n}\right],
\]
where $H_m=\sum_{j=1}^m j^{-1}$ and $H_0=0$. The factor
$e^{-\gamma a}$ removes the Euler-constant term. In particular,
$\widehat F(0,0;a)=e^{-\gamma a}/\Gamma(1+a)$ has derivative zero
at $a=0$, consistent with the initial lifted state
$(0,0,0,1)^\top$ in the coordinate order below.

Denoting the $(1,1)$ entry of $\mathcal{M}_n(k,n)$ by $c_n := \frac{2}{2n+1}$, the derivatives of the rank-$2$ CMF entries with respect to the shift are
\[
\partial_n r_k=r_k\left(-\frac2{2k-2n+1}-\frac1{k+n+1}\right),
\]
\[
\partial_n r_n=r_n\left(\frac2{2n+1}-\frac1{k+n+1}
+\frac2{2k-2n-1}\right),
\]
\[
\partial_n R=R\left(-\frac2{2n+1}+\frac2{2k-2n-1}\right),
\qquad \partial_n c_n=-\frac4{(2n+1)^2}.
\]
In the coordinate ordering $(\partial S,\partial F,S,F)^\top$,
the lifted matrices are
\[
\widetilde{\mathcal M}_k=
\begin{pmatrix}
1&1&0&0\\
0&r_k&0&\partial_n r_k\\
0&0&1&1\\
0&0&0&r_k
\end{pmatrix},\qquad
\widetilde{\mathcal M}_n=
\begin{pmatrix}
c_n&R&\partial_n c_n&\partial_n R\\
0&r_n&0&\partial_n r_n\\
0&0&c_n&R\\
0&0&0&r_n
\end{pmatrix}.
\]
These are the finite-path infinitesimal lifts. Differentiating the continuous-shift evaluation $\sum_{k=0}^\infty \widehat{F}(k,n;a) = \frac{2 e^{-\gamma a}}{(\frac{1}{2})_{n+a} \pi}$ at $a = 0$ via $\psi(n + \frac{1}{2}) = -\gamma - 2\ln 2 + 2O_n$ yields
\[
\sum_{k=0}^{\infty} F(k,n)\bigl[-2(O_{k-n} - O_{-n}) - H_{k+n}\bigr] = \frac{2^{n+1}}{(2n-1)!!\,\pi}\bigl(2\ln 2 - 2O_n\bigr) \qquad (n \in \mathbb{Z}_{\ge 0}).
\]
In particular, at $n = 0$ and $n = 1$ this specializes to the companion $1/\pi$ identities
\begin{align*}
\sum_{k=0}^{\infty} \frac{(-1)^k \left(\frac{1}{2}\right)_k^3 (4k+1)}{k!^3}\bigl(2O_k + H_k\bigr) &= -\frac{4\ln 2}{\pi}, \\
\sum_{k=0}^{\infty} \frac{(-1)^k \left(\frac{1}{2}\right)_k^2 \left(-\frac{1}{2}\right)_k (4k+1)}{k!^2 (k+1)!}\bigl[-2(O_{k-1} - O_{-1}) - H_{k+1}\bigr] &= \frac{8(\ln 2 - 1)}{\pi}.
\end{align*}
Justifying term-by-term differentiation of these infinite sums requires a separate analytic hypothesis such as the local uniformity in Proposition~\ref{prop:local-uniform} (see Remark~\ref{rem:convergence-domains}).
\end{example}

\begin{remark}[Convergence domains for the continuous-shift family]\label{rem:convergence-domains}
By Stirling's formula, uniformly for $a$ in compact subsets of a fixed
parameter domain,
\[
\widehat{F}(k,n;a)=\mathcal{O}_K\bigl(k^{-1/2-2n-2\operatorname{Re}a}\bigr)
\qquad (k\to\infty).
\]
When $n\ge1$, absolute and locally uniform convergence follows from the
Weierstrass $M$-test on compact subsets of the half-plane
$\operatorname{Re}a>\frac14-n$. In particular, every sufficiently small
disk about $a=0$ is contained in this half-plane, so
Proposition~\ref{prop:local-uniform} applies.

For $n=0$, the series is alternating and the relevant convergence
half-plane is $\operatorname{Re}a>-\frac14$. This is an open
neighbourhood of $a=0$; for example, it contains every closed disk
$|a|\le r$ with $r<\frac14$. To justify the assertion carefully, write
$\widehat F(k,0;a)=(-1)^k b_k(a)$. On any compact set
$K\subset\{a:\operatorname{Re}a>-\frac14\}$, the gamma-ratio
asymptotics, uniformly in $a\in K$, give
\[
b_k(a)=\mathcal{O}_K\bigl(k^{-1/2-2\operatorname{Re}a}\bigr),
\qquad
b_{k+1}(a)-b_k(a)
=\mathcal{O}_K\bigl(k^{-3/2-2\operatorname{Re}a}\bigr).
\]
Since $\min_{a\in K}\operatorname{Re}a>-\frac14$, the second bound is
summable uniformly on $K$, and $b_k(a)\to0$ uniformly there. The
uniform Dirichlet (summation-by-parts) test therefore gives locally
uniform convergence of $\sum_{k\ge0}(-1)^k b_k(a)$. Its sum is
holomorphic on this half-plane.

The same argument applies to the differentiated summands. Indeed,
logarithmic differentiation introduces at most a factor of order
$\log k$, so on compact subsets of the half-plane,
\[
\partial_a b_k(a)=\mathcal{O}_K\bigl(k^{-1/2-2\operatorname{Re}a}\log k\bigr),
\quad
\partial_a b_{k+1}(a)-\partial_a b_k(a)
=\mathcal{O}_K\bigl(k^{-3/2-2\operatorname{Re}a}\log k\bigr).
\]
The latter bound is again summable uniformly on $K$, and the former
sequence tends uniformly to zero. Thus the differentiated alternating
series also converges locally uniformly near $a=0$. Equivalently, one
may apply the standard theorem on locally uniform limits of holomorphic
functions together with Cauchy's integral formula on a small circle
about the origin. Term-by-term differentiation at $(n,a)=(0,0)$ is
therefore justified; the half-plane restriction is not an obstruction.
\end{remark}

\begin{remark}\label{rem:adegoke-link}
The upper-Pochhammer deformation and the continuous-shift deformation
are different families. Applying the finite-path lift theorem to either
family is valid when its parameter-dependent CMF identities hold; the
resulting harmonic summands are those obtained by differentiating that
specific family.
\end{remark}

\section{Arithmetic Height and Diophantine Questions}\label{sec:diophantine}

The analytic convergence results for the diagonal Pad\'e approximants do not,
by themselves, provide bounds for the heights of their rational values at
$z=1$.  Such bounds are indispensable for any Diophantine application.
In particular, clearing the denominators of the Taylor coefficients does
not automatically clear the denominators introduced by solving the Pad\'e
Hankel system.  The latter operation involves division by a Hankel
determinant, whose prime factors and size require independent control.

The following standard conditional implication records precisely the type of estimates
that would be sufficient for a future Diophantine application.

\begin{proposition}[Conditional irrationality-exponent criterion]
\label{prop:conditional-mu}
Let $x$ be irrational, and let $p_j/q_j$ be a sequence of distinct rational
numbers in lowest terms, with $q_j>0$ and $q_j\to\infty$.  Suppose that there are
constants $\alpha,\beta>0$ such that
\[
 \left|x-\frac{p_j}{q_j}\right|
 \leq \exp\bigl(-\alpha j+o(j)\bigr),
 \qquad
 q_j\leq \exp\bigl(\beta j+o(j)\bigr)
 \quad (j\to\infty).
\]
Then the irrationality exponent of $x$ satisfies
\[
 \mu(x)\geq \frac{\alpha}{\beta}.
\]
\end{proposition}

\begin{proof}
Fix any $\nu$ with $0<\nu<\alpha/\beta$. Choose $\varepsilon>0$
so small that $\alpha-\varepsilon>\nu(\beta+\varepsilon)$. For all
sufficiently large $j$, the hypotheses give
\[
\left|x-\frac{p_j}{q_j}\right|
\le e^{-(\alpha-\varepsilon)j},
\qquad
q_j\le e^{(\beta+\varepsilon)j}.
\]
Consequently,
\[
\left|x-\frac{p_j}{q_j}\right|
<e^{-\nu(\beta+\varepsilon)j}
\le q_j^{-\nu}.
\]
Since the rational numbers are distinct, this gives infinitely many
approximations with exponent $\nu$. Letting $\nu$ increase to
$\alpha/\beta$ proves the claim.
\end{proof}

\begin{remark}[A necessary distinction between error and linear forms]
\label{rem:mu-convention}
The criterion above uses an estimate for the rational approximation error
$|x-p_j/q_j|$.  It therefore yields the ratio $\alpha/\beta$, not
$1+\alpha/\beta$.  A different estimate for the linear form
$|q_jx-p_j|$ must be stated and proved separately; the extra factor of
$q_j$ cannot be inserted by changing notation.
\end{remark}

\subsection{The Pad\'e denominator-height obstruction}

For clarity, the obstruction already occurs at the first nontrivial Pad\'e
order.  For $n=0$, the first Taylor coefficients of the generating function
are
\[
 c_0=1,\qquad c_1=-\frac58,\qquad c_2=\frac{243}{512}.
\]
Writing the normalized $[1/1]$ approximant as
\[
 [1/1]_{f_0}(z)=\frac{1+a_1z}{1+b_1z},
\]
the coefficient-matching equations give
\[
 b_1=-\frac{c_2}{c_1}=\frac{243}{320},
 \qquad
 a_1=c_1+b_1=\frac{43}{320}.
\]
Thus
\[
 [1/1]_{f_0}(1)=\frac{363}{563}.
\]
The denominator coefficient has an odd factor $5$ in its denominator.
Consequently, a power of $2$ alone does not clear the coefficients of the
Pad\'e numerator and denominator, even at $M=1$. 
It does not rule out a more general height estimate that also controls the
Hankel determinants.

Moreover, the Stahl convergence-in-capacity theorem invoked in
Section~\ref{sec:pade} does not by itself establish a pointwise limit for
$|B_M(1)|^{1/M}$.  Such a limit, or a suitable one-sided bound along a
specified subsequence, would require additional strong asymptotics and
control of Pad\'e poles near $z=1$.  We do not assume such a result here.

\subsection{Harmonic coefficients and their common denominators}

The parameter derivatives considered in
Section~\ref{sec:deformations} introduce ordinary and odd harmonic numbers.
At coefficient index $k$, the denominators in
\[
 H_k=\sum_{r=1}^k\frac1r,
 \qquad
 O_k=\sum_{r=1}^k\frac1{2r-1}
\]
are individually cleared, for example, by
$\operatorname{lcm}(1,\ldots,\max\{k,2k-1\})$.
For the first $2M+1$ coefficients, a simple common multiple is therefore
$\operatorname{lcm}(1,\ldots,4M)$ (with a harmless adjustment for fixed
shift-dependent terms).  The prime number theorem gives
\[
 \log\operatorname{lcm}(1,\ldots,4M)=4M+o(M).
\]
This is only a coefficient-level clearing estimate.  It does not bound the
height of the solution of the Pad\'e Hankel system, since its determinant
may introduce further prime factors.  Nor does the estimate establish a
Pad\'e error rate for the differentiated, harmonic companion series.
Accordingly, no harmonic irrationality-exponent bound is claimed.

\begin{remark}[Open arithmetic problem]
\label{rem:arithmetic-open}
A rigorous Diophantine application of the present Pad\'e construction would
require, at minimum:
\begin{enumerate}
\item an explicit common-denominator bound for the Taylor coefficients;
\item upper bounds for the numerator and denominator heights obtained
      after solving the Pad\'e Hankel system, including determinant factors;
\item pointwise error estimates at $z=1$ for the relevant Pad\'e
      approximants, on an infinite sequence of orders;
\item proof that the reduced rational approximants are distinct and that
      their denominators tend to infinity.
\end{enumerate}
For harmonic deformations, the corresponding coefficient and determinant
bounds, as well as the approximation error for the differentiated series,
must be established separately.  These are open tasks in the present
manuscript, not consequences of the CMF deformation theorem or of Stahl's
capacity convergence alone.
\end{remark}

\section{Concluding Remarks}\label{sec:concluding}

We have embedded the shifted Bauer--Ramanujan family into a rank-$2$
Conservative Matrix Field and established the associated WZ certificate.
The rank-$2$ field is an explicit finite-dimensional encoding of the WZ
recurrence; the broader benefit of the CMF viewpoint is that the
finite-path infinitesimal deformation theorem applies uniformly to
parameter-dependent lattice systems and makes the product-rule structure
transparent.
For the generating functions, we identified the Stahl-capacity root-rate
under the stated Stahl-compact hypothesis; this is a capacity-asymptotic
statement and is not asserted to be a pointwise Pad\'e error limit at
$z=1$.  We also proved a finite-path infinitesimal CMF deformation theorem
and supplied a corrected rank-$4$ continuous-shift construction for
harmonic companion series.

The arithmetic height of the resulting Pad\'e rational approximants
remains a separate problem. In particular, we do not claim unconditional
power-of-two denominator cancellation or unconditional irrationality
exponent bounds here.  Proposition~\ref{prop:conditional-mu}
gives a conditional criterion that could be applied if suitable
approximation-error and denominator-height estimates are proved.  The
necessary Pad\'e determinant bounds and pointwise asymptotics remain open.

Several directions for further investigation are natural:
\begin{enumerate}
\item \textbf{Arithmetic heights of Pad\'e approximants.}  Obtain explicit
      bounds for the determinants and solutions of the Pad\'e Hankel
      systems, including odd-prime factors, and combine them with
      pointwise approximation estimates where available.
\item \textbf{Higher-order and multi-parameter deformations.}  Iterating
      the block deformation or using several parameters may produce
      higher-rank CMFs for series involving generalized harmonic numbers.
      Their arithmetic denominator growth must be analyzed independently.
\item \textbf{Exact coboundary reductions.}  Polynomial coboundary
      transformations in the sense of~\cite{David2023, Elimelech2024} may provide
      alternative rational recurrences and useful arithmetic information;
      any resulting denominator cancellation would require a separate
      proof.
\end{enumerate}

\section{Acknowledgments}
We thank Prof.~B.~C.~Berndt for helpful correspondence.


\begin{thebibliography}{10}

\bibitem{Adegoke2026}
K.~Adegoke, \emph{New generalizations of two Ramanujan series for $1/\pi$}, preprint, version~5, \texttt{arXiv:2609.09209} (2026).

\bibitem{Bailey35}
W.~N.~Bailey, \emph{Generalized Hypergeometric Series}, Cambridge Tracts in Math. Math. Phys., no.~32, Cambridge University Press, 1935.

\bibitem{Bauer1859}
G.~Bauer, \emph{Von den Coefficienten der Reihen von Kugelfunctionen einer Variablen}, J. Reine Angew. Math. \textbf{56} (1859), 101--121.

\bibitem{Berndt1994}
B.~C.~Berndt, \emph{Ramanujan's Notebooks, Part~IV}, Springer-Verlag, New York, 1994.

\bibitem{Borwein1987}
J.~M.~Borwein and P.~B.~Borwein, \emph{Pi and the AGM: A Study in Analytic Number Theory and Computational Complexity}, Wiley-Interscience, New York, 1987.

\bibitem{David2023}
O.~David, \emph{The conservative matrix field}, preprint, \texttt{arXiv:2303.09318} (2023).

\bibitem{Elimelech2024}
R.~Elimelech, O.~David, C.~De~la~Cruz~Mengual, R.~Kalisch, W.~Berndt, M.~Shalyt, M.~Silberstein, Y.~Hadad, and I.~Kaminer, \emph{Algorithm-assisted discovery of an intrinsic order among mathematical constants}, Proc. Natl. Acad. Sci. U.S.A. \textbf{121} (2024), no.~25, e2321440121.

\bibitem{Guillera2002}
J.~Guillera, \emph{Some binomial series obtained by the WZ-method}, Adv. in Appl. Math. \textbf{29} (2002), no.~4, 599--603.

\bibitem{Ramanujan1914}
S.~Ramanujan, \emph{Modular equations and approximations to $\pi$}, Quart. J. Math. \textbf{45} (1914), 350--372.

\bibitem{Stahl1997}
H.~Stahl, \emph{The convergence of Pad\'e approximants to functions with branch points}, J. Approx. Theory \textbf{91} (1997), no.~2, 139--204, doi:10.1006/jath.1997.3141.

\bibitem{Zudilin2008}
W.~Zudilin, \emph{Ramanujan-type formulae for $1/\pi$: A second wind?}, in \emph{Modular Forms and String Duality}, Fields Inst. Commun., vol.~54, Amer. Math. Soc., Providence, RI, 2008, pp.~179--188.

\end{thebibliography}
\end{document}